\documentclass[onefignum, onetabnum]{siamart251216}

\usepackage{lipsum}
\usepackage{amsfonts}
\usepackage{graphicx}
\usepackage{epstopdf}
\usepackage{algorithmic}
\usepackage{amsopn}
\usepackage{bm}
\usepackage{tikz}
\usepackage{mathtools}
\usepackage{verbatim}
\usepackage[table]{xcolor}
\makeatletter
\renewcommand*\env@matrix[1][\arraystretch]{%
  \edef\arraystretch{#1}%
  \hskip -\arraycolsep
  \let\@ifnextchar\new@ifnextchar
  \array{*\c@MaxMatrixCols c}}
\makeatother

\ifpdf
  \DeclareGraphicsExtensions{.eps,.pdf,.png,.jpg}
\else
  \DeclareGraphicsExtensions{.eps}
\fi

\newsiamremark{remark}{Remark}
\newsiamremark{hypothesis}{Hypothesis}
\crefname{hypothesis}{Hypothesis}{Hypotheses}
\newsiamthm{claim}{Claim}
\newsiamremark{fact}{Fact}
\crefname{fact}{Fact}{Facts}
\newsiamremark{prop}{Proposition}
\newsiamremark{assumption}{Assumption}
\newsiamremark{notation}{Notation}
\newsiamremark{cor}{Corollary}
\newtheorem*{proof_outline}{Outline of the proof}
\newsiamremark{algo}{Algorithms}
\newsiamremark{defn}{Definition}

\DeclareSymbolFont{matha}{OML}{txmi}{m}{it}

\newcommand{\C}{\mathbb{C}}

\newcommand{\s}{\bm{s}}
\let\LatexCaron\v
\renewcommand{\v}{\bm{\nu}}

\newcommand{\ds}{\bm{\delta}_s}
\newcommand{\dv}{\bm{\delta}_v}

\title{Quadratic reformulation and series expansion of the power flow equations on radial networks
\thanks{Submitted to the editors on December 29th, 2026.}
\funding{This work was funded by the Swiss National Science Foundation under grant nr. 200021\_215336}
}

\author{Jim D\'elitroz\thanks{Institute of Sustainable Energy, HES-SO Valais-Wallis, CH-1950 Sion, Switzerland (\email{jim.delitroz@hevs.ch}, \email{robin.delabays@hevs.ch}).}
\and Robin Delabays\footnotemark[2]}

\headers{Quadratic power flows}{J. D\'elitroz and R. Delabays}

\ifpdf
\hypersetup{
  pdftitle={Quadratic reformulation and series expansion of the power flow equations on radial networks},
  pdfauthor={J. D\'elitroz and R. Delabays}
}
\fi

\begin{document}

\maketitle

\begin{abstract}
The power flow equations are at the core of power grid operation and planning.
This set of transcendental equations is typically solved using computationally heavy iterative solvers whose reliability requires conservative operating states. 
While these approaches have proven efficient for daily operation, they are mathematically unsatisfactory.
Indeed, the traditional formulation of the power flow equation allows limited insights into the system they model.
Furthermore, the computational burden of solving the power flow equations prevents some theoretical investigations that would require intensive computations, e.g., $n-k$ security assessment or probabilistic load flows, to name but a few.
In this manuscript, we propose a quadratic formulation of the power flow equations on radial networks. 
First, this new formulation allows for an exact series expansion of the solution, that can be then approximated to arbitrary order. 
Second, our quadratic form opens the perspectives of analytical investigation of the power flows, in particular compared to their traditional transcendental form.
\end{abstract}



\section{Introduction}
The power flow equations~\cite[sect. 3.5]{machowski2008power} relate power and voltage in AC power grids. 
They are derived from Ohm's law and are generally valid for any voltage level and grid topology. 
In practice, grid operators need to solve these equations for operation and planning. 
On short time scales, the power flow equations are used to estimate the current state for the power system and anticipate the needs in generation, curtailment, or redispatch. 
On longer time scales, the power flow equations are coupled with demographic, societal, and climatic scenarios. 
Their output serves for grid development plans.

Mathematically speaking, for a power grid composed of $n$ electrical buses (the nodes of the network), the power flow equations are made of $2n$ equations in $4n$ nodal variables, $2n$ of which are unknowns. 
Namely, at node $i$, the variables are active power ($p_i$), reactive power ($q_i$), voltage amplitude ($v_i$), and voltage angle ($\theta_i$). 
In their traditional form [see \eqref{eq:pf_eqns}], these equations are transcendental and therefore cannot be solved analytically without reformulation. 

To solve the power flow equations, grid operators usually rely on commercial softwares that approximate the solution by iterative solvers, such as Newton-Raphson~\cite[sect. 10.5]{bergen2006power}. 
While such methods are well-established and provide satisfactory results for a modest, regular grid operation, they are computationally heavy. 
They also tend to fail to converge to an appropriate solution when the system is heavily loaded or ill-conditioned (e.g., on radial grids or when the ratio between resistance and reactance is large~\cite{alhajri2010exploiting}). 
Furthermore, the high computation time is prohibitive for some relevant explorations, such as security assessment or probabilistic load flows. 

For security assessment purpose, grid operators regularly solve the power flow equations on their system with one device (bus, line, plant) removed. 
As long as the voltages and power flows in the solution remain in prescribed security margins, the system is considered safe against device failures. 
This is called $n-1$ security. 
For critical infrastructures, grid operators may need to perform a similar security assessment against the failure of two, three, or more devices, i.e., $n-2$, $n-3$, or $n-k$ security. 
Obviously, the number of combinations grows exponentially, and soon becomes numerically intractable. 
A faster solver would allow a more extensive $n-k$ security assessment.

The goal of the \emph{probabilistic load flows}~\cite{abbasi2023probabilistic} is to work with distributions of voltages and powers instead of fixed, deterministic values. 
The idea is to get an estimate of the magnitude and frequency of extreme events such as line overload or large voltage deviation. 
A very natural approach to the probabilistic load flows is to use a Monte Carlo scheme. 
Using known, empirical distribution of power consumptions and generations for solving the power flow equations yields empirical distributions of voltages and power flows. 
However, this approach is computationally heavy so that the resolution time is the bottleneck in this field.

Over the course of the last decades, many simplifications or reformulations of the power flows were proposed. 
Each of these versions of the power flow equations can be distinguished by the purpose it serves, the assumptions it relies on, and the level of approximation it induces.
It is beyond the scope of this manuscript to draw a comprehensive list of such reformulations. 
Nevertheless, a review of the main ones will clarify the contribution of our framework.
For more comprehensive surveys, we refer the reader to recent reviews~\cite{karimi2019application, mohit2020development, varets2021evaluation}. 
Molzahn and Hiskens~\cite{molzahn2019survey} also provide a review of power flows relaxations that overlap with the question of reformulations thereof.

High voltage, transmission grids are often approximated by a lossless system~\cite[sect.~2.2.5]{low2026power}. 
The very purpose of transmitting power at high voltage level is to reduce dissipation. 
Neglecting losses is therefore a mild assumption in regard of the computational benefit it carries. 
In particular, under the lossless approximation, active power $p$ (resp. reactive power $q$) decouples from the voltage amplitude $v$ (resp. voltage angle $\theta$). 
The resulting system of equations, referred to as the \emph{Fast Decoupled Power Flow (FDPF)}, is then block diagonal and hence cheaper to solve. 
The solution obtained however only solves an approximate problem. 
Furthermore, such approximated system has been reported to fail converging in adversarial conditions~\cite{iwamoto1981load}.

It is worth noticing that under a reasonable additional assumption, the power flow equations take a form very familiar to the dynamical systems community. 
In transmission grids, the voltage magnitude hardly deviates from its nominal value and can safely be assumed as constant. 
Under this additional assumption, any solution of the power flow equations is a phase-locked solution of the famous networked Kuramoto model.

In the context of low voltage, distribution grids, the most common reformulation of the power flow equations is the set of \emph{DistFlow equations}, first introduced by Baran and Wu~\cite{baran1989network,baran1989optimal} (see Ref.~\cite[sect.~5.2]{low2026power} for a recent overview). 
The DistFlow model is restricted to radial grids (which is a reasonable assumption at the distribution level) and gets rid of the voltage phase angles at the price of introducing new variables. 
Instead of the $2n$ transcendental equations in $4n$ variables of the original power flows, DistFlow formulates the problems in terms of $4n-2$ complex, polynomial equations in $6n-3$ variables.
The reformulation is exact and only requires the network to be radial, even though some generalizations to meshed networks have been proposed~\cite{haque2000general}. 

Also restricted to radial distribution grids, Cespedes~\cite{cespedes1990new} proposed in 1990 a recursive reformulation of the power flow equations relying on the Pythagorean relation between trigonometric functions. 
Following Cespedes' insight, a whole corpus of articles proposed variations around the same idea.
In particular, Cespedes' approach was generalized to different types of loads~\cite{haque1996load, eminoglu2005new} and to weakly meshed networks~\cite{luo1990efficient, rajicic1994voltage, haque1996load}.
However, the recursive nature of this approach requires to apply some \emph{backward and forward sweep} techniques, solving the equations multiple times~\cite[sect. 5.4]{low2026power}.

The major obstacle to the resolution of the above reformulations is that they remain nonlinear. 
As the vast majority of power systems are operated far from any critical point, their linearized solution should be a decent approximation of the real solution~\cite{coffrin2014linear}. 
Usually, the linearization is a way to analyze the deviation of the system from a known solution, obtained from the full nonlinear equations. 

In this manuscript, we follow similar avenue as the DistFlow approach. 
Namely, we focus on radial, distribution grids. 
Under this assumption (and this assumption only), we propose an exact reformulation of the power flow equations as a quadratic form. 
Our starting point is very close to that of \emph{Jabr's relaxation}~\cite{jabr2006radial}, based on a change of variables proposed in~\cite{gomezexposito1999reliable}.
In comparison with the original, transcendental form of the equations, our quadratic reformulation opens the way to a whole set of new solving algorithms. 

In particular, we show that our quadratic form formulation allows for a series expansion of the solution to the power flow equations. 
This series expansion is recursive and relies on purely system-dependent quantities that need to be determined once and for all at the recursion's initial step. 
Therefore, contrary to the standard Taylor expansion, our series expansion does not need the computation of higher-order derivatives.

After a brief recap of the needed mathematical tools in section~\ref{sec:prelim}, we state our main results, i.e., the quadratic form reformulation of the power flow equations in section~\ref{sec:main}. 
For the sake of readability, proofs are deferred to Appendices~\ref{sec:proof1} and \ref{app:quadratic_proof}. 
The series linearization of the quadratic form is described in section~\ref{sec:linear} and the computation of higher-order terms is performed in section~\ref{sec:higher}. 
Finally, conclusions are drawn in section~\ref{sec:conclusions}.

\section{Mathematical framework}\label{sec:prelim}
We introduce the graph-theoretical background needed for the remainder of the manuscript as well as the power flow equations, together with the corresponding notations. 
We further show how the power flow equations can be reformulated as an edge-flow problem.

\subsection{Graph theory}
A \emph{graph} is defined as a (finite) set $\mathcal{N}$, whose elements we call \emph{nodes} or \emph{vertices}, and a set $\mathcal{E}\subset{\cal N}\times{\cal N}$ of pairs of nodes identifying \emph{edges}. 
Two nodes $t,u\in\mathcal{N}$ are \emph{adjacent} if the pair $\{t,u\}\in\mathcal{E}$.
Moreover, each edge $e$ is assigned an orientation: either $e=(u,t)$ or $e=(t,u).$
The \emph{source} of the edge $(t,u)$ is $t$, and we call $u$ its \emph{sink}.

The \emph{adjacency matrix} of a graph is the symmetric matrix $A\in\mathbb{R}^{\lvert\mathcal{N}\rvert\times\lvert\mathcal{N}\rvert}$ such that 
\begin{align}
    A_{ij} &= \begin{cases}
        1\, , & \text{ if }\{i,j\}\in\mathcal{E}\, ,\\
        0\, , & \text{ else. }
    \end{cases}
\end{align}
We say that another symmetric matrix $A'\in\mathbb{R}^{\lvert\mathcal{N}\rvert\times\lvert\mathcal{N}\rvert}$ matches the \emph{adjacency pattern} of the graph if $A'_{ij}=0\Leftrightarrow A_{ij}=0.$ In this case, $A'$ is a \emph{weighted adjacency matrix} for the graph, where the entry $A'_{ij}$ encodes the weight of the edge $\{i,j\}.$

The \emph{(weighted) incidence matrix} of an oriented graph is $E\in\mathbb{R}^{\lvert\mathcal{N}\rvert\times \lvert\mathcal{E}\rvert}$ with
\begin{align}
    E_{il} &=\begin{cases}
        b\, , &\text{if node $i$ is the source of edge $l$,}\\
        -b\, , &\text{if node $i$ is the sink of edge $l$,}\\
        0\, , &\text{else,}
    \end{cases}
\end{align}
where $b$ stands for the weight of edge $l$.
We also define the source- and sink-incidence matrices $E_+$, $E_-$ as
\begin{align} 
    (E_+)_{il} &= \begin{cases}
        b\, , &\text{if $E_{il}$ = $b>0\, ,$}\\
        0\, , &\text{else,}
    \end{cases} 
    &
    (E_-)_{il} &= \begin{cases}
        \lvert b\rvert\, , & \text{if $E_{il}$ = $b<0\, ,$}\\
        0\, , &\text{else,}
    \end{cases}
\end{align}
so that $E = E_+-E_-$. 

\subsection{Graph of the power grid}
We associate the power network with a graph, where nodes are agents or buses of the system, typically consumers or producers. 
The edges of the graph model the electrical lines which connect the agents and convey power. 
We denote by $n$ the number of agents in the system, and add a slack bus labeled as node 0, to connect our network to the rest of the grid (typically, the higher-voltage transmission network). 

Given an electrical line between buses $t$ and $u$, the real positive quantities $B_{tu}$ and $G_{tu}$ denote respectively its susceptance and conductance, so that
the associated complex admittance is $Y_{tu}=-G_{tu}+iB_{tu}$. 
The pattern of the admittance matrix $Y\in\C^{(n+1)\times(n+1)}$ matches the adjacency pattern of the grid's graph, so that two nodes $t$ and $u$ satisfy $Y_{tu}\neq0$ if and only if an electrical line connects them. 
We assume that shunt admittances can be neglected so that the diagonal entries of $Y$ are null. We emphasize that the matrix $Y$ in itself fully describes the network. Henceforth, when some quantity will be called network-invariant, it will mean that it can be directly obtained from $B$ and $G$, without any dependency in varying quantities such as power or voltage.

Finally, we build the weighted incidence matrix $E$ so that the weight associated to each line is its susceptance.
By convention, we also remove in $E$ the row corresponding to the slack bus so that its dimensions are $n\times \lvert\mathcal{E}\rvert$. 

    In the following, we will consider every network to be supported by an acyclic (or radial, or tree) graph. Distribution grids fulfill this requirement most of the time~\cite[sect.~2.2.3]{machowski2008power}, so that the upcoming study is mostly relevant in the context of lower-voltage distribution grids. A first mathematical observation is that in a radial graph, ${\lvert\mathcal{E}\rvert=\lvert\mathcal{N}\rvert-1}$. As a consequence, after removing the row corresponding to the slack node, the incidence matrix is square.

\begin{remark}\label{rmk:orientation}
    The construction of $E$ implicitly introduces an ordering of the edges and an orientation. 
    Without loss of generality, we define the slack node to be the root of the tree and every edge to point toward the exterior, so that if $e=(t,u)$, then ${\rm dist}(0,u) = {\rm dist}(0,t)+1$. A consequence of this choice is that every node is the sink of exactly one edge, giving full-rank to the sink-incidence matrix $E_-$.
    Moreover, without loss of generality, we order the edges so that their labels match those of their sinks. The matrix $E_-$ is thus diagonal.
\end{remark}

\begin{figure}
    \centering
    \includegraphics[width = 0.4\textwidth]{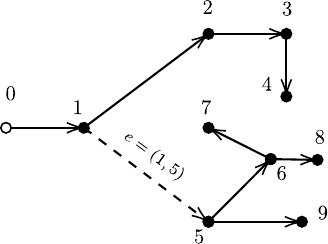}
    \caption{An oriented tree rooted at node 0. 
    Each edge is oriented away from node 0 and indices increase along edges. 
    The highlighted edge $e=(1,5)$ has descendant set $\varrho_{(1,5)}=\{5,6,7,8,9\}$.}
    \label{fig:varrho_e}
\end{figure}

Finally, for an edge $e$, we define the set $\varrho_e\subseteq{\cal N}$ of its descendants,
\begin{align}\label{eq:rho_e}
    \varrho_e &= \{u\in\mathcal{N}\mid\text{ the path }0\mapsto u\text{ contains the edge }e\}\, .
\end{align}
This notion can be seen as a dual to the path.
If for a node $i$ we define $\rho_i=\{e\in\mathcal{E}\mid\text{ the path $0\mapsto i$ contains $e$}\}$, then $\varrho_e=\{i\in\mathcal{N}\mid e\in\rho_i\}.$
According to \cite{jacobs2008incidence}, the inverse $E^{-1}$ of the signed incidence matrix contains complete information about the descendants of the edges, in the sense that
\begin{align}
    \left(E^{-1}\right)_{ei} &\neq 0 &&\iff & i &\in \varrho_e\, .
\end{align}
Figure \ref{fig:varrho_e} illustrates this notion on a toy example.

\subsection{Power flow equations}
In electrical grids, the relation between voltage and power is commonly modeled by the power flow equations~\cite[sect.~3.5]{machowski2008power}, themselves directly derived from Ohm's and Kirchhoff's laws. 
The system that we study consists in the following $2n$ nonlinear equations:

\begin{align}\label{eq:pf_eqns}
\begin{split}
    p_i &= \sum_{j\sim i}B_{ij}v_iv_j\sin(\theta_i-\theta_j)+G_{ij}\left(v_i^2-v_iv_j\cos(\theta_i-\theta_j)\right)\, ,\\
    q_i &= \sum_{j\sim i}-G_{ij}v_iv_j\sin(\theta_i-\theta_j)+B_{ij}\left(v_i^2-v_iv_j\cos(\theta_i-\theta_j)\right)\, ,
\end{split}
\end{align}
for $i\in\{1,...,n\}$. 
Among the variables $p_i$, $q_i$, $v_i$, and $\theta_i$ two need to be fixed by operating conditions and the two others are unknowns. 
Typically, at generators, $p_i$ (active power) and $v_i$ (voltage) are fixed and the equations are solved for $q_i$ (reactive power) and $\theta_i$ (phase). 
At loads, $p_i$ and $q_i$ are usually fixed and the equations are solved for $v_i$ and $\theta_i$. 
Accordingly, generators (resp. loads) are called PV-nodes (resp. PQ-nodes). 
At the distribution level, the vast majority of nodes are consumers, i.e., mainly loads. 
Hence, for conciseness we consider all nodes as PQ-nodes, even though the upcoming results do not depend on the type of the nodes.
The unknowns of this system are then the voltage magnitudes $v_i$ and phase angles $\theta_i$ at each node $i\geq 1$, with the convention that the voltage of the slack node is fixed. 
On the other hand, the active and reactive powers $p_i, q_i$ are parameters of the system, since their variations come from external factors such as consumer behavior or weather fluctuations.
\begin{remark}
Note that the power balance is also satisfied at slack node $i=0$, which determines how much active and reactive power must be drawn from (or injected to) the higher-voltage grid. The quantities $p_0$ and $q_0$ are thus outputs of the model, they do not constrain it.
\end{remark}

\subsection{An edge-flow problem}

The system \eqref{eq:pf_eqns} dictates the value of the voltages so that the power balance at each node is satisfied. 
In an equivalent reformulation, the unknowns are branch values, defined for every adjacent pair of nodes $i,j$:
\begin{align}
\begin{split}
    x_{ij} &\coloneqq \sin(\theta_i-\theta_j)=-x_{ji}\, ,\\
    w_{ij} &\coloneqq v_iv_j = w_{ji}\, .
\end{split}
\end{align}
Let us also introduce the "loss rate" of a branch, $k_{ij}:=G_{ij}/B_{ij}$ and suppose that the phase angle difference is bounded by $\pi/2$ on each line, which is a very conservative assumption in practice. 
Then the cosine is positive and can be expressed in terms of $x_{ij}$ unequivocally, 
so that the power flow problem \eqref{eq:pf_eqns} translates to
\begin{align}\label{eq:pf_eqns_flow}
\begin{split}
    p_i &= \sum_{j\sim i}B_{ij}w_{ij}\left(x_{ij}+k_{ij}(\frac{v_i}{v_j}-\sqrt{1-x_{ij}^2})\right)\, ,\\
    q_i &= \sum_{j\sim i}B_{ij}w_{ij}\left(-k_{ij}x_{ij}+\frac{v_i}{v_j}-\sqrt{1-x_{ij}^2}\right)\, .
\end{split}
\end{align}

\begin{remark}
    Since our network is assumed to be radial, the equations~\eqref{eq:pf_eqns_flow} suffice to capture the full system's state. 
    One would otherwise need additional equations accounting for cycle flows, see for example Refs.~\cite{balestra2019multistability, coletta2016topologically}.
\end{remark}

\section{Main results}
\label{sec:main}
We state here our main mathematical results with outlines of the associated proofs.
Complete, rigorous proofs are provided in Appendices~\ref{sec:proof1} and \ref{app:quadratic_proof}. 

\begin{theorem}[Equivalence]\label{thm:equivalence}
    The system (\ref{eq:pf_eqns}) of $2n$ equations in $2n$ real unknowns is equivalent to the following system of $n$ equations in $n$ unknowns $\{\nu_i\}_{1\leq i\leq n}$
    \begin{align}\label{eq:final-form eqn}
        4\nu_t\nu_u = L_{0}^{(e)} + \sum_{i\in\varrho_e}L_{1,i}^{(e)}\nu_i+\sum_{i,j\in\varrho_e}L_{2,ij}^{(e)}\nu_i\nu_j\, ,
    \end{align}
    where for each fixed $e=(t,u)$, the coefficients $L_0^{(e)}\in\mathbb{R}$, $L_1^{(e)}\in\mathbb{R}^{n}$, and $L_2^{(e)}\in\mathbb{R}^{n\times n}$ only depend on the network's operating point $\bm{p}$, $\bm{q}$ and admittance matrix $Y$. 
    The variables $\nu_i$ used to express this system actually coincide with the squared voltage magnitude, $\nu_i=v_i^2$.
\end{theorem}

\begin{remark}
    It is worth noting the relationship between $\eqref{eq:final-form eqn}$ and the tree structure, in the sense that the equation corresponding to edge $e$ only features the unknowns on the nodes of $\varrho_e$. In particular, if $e=(t,u)$ where $u$ is a leaf of the tree ($u$ has no child node), then
    \begin{equation}\label{eq:leaf_eqn}
        \nu_t=\frac{1}{4\nu_u}L_{0}^{(e)}+\frac{1}{4}L_{1,u}^{(e)}+\frac{1}{4}L_{2,uu}^{(e)}\nu_u.
    \end{equation}
    
\end{remark}

\begin{proof_outline}
    The full proof is deferred to appendix~\ref{sec:proof1}. 
    We provide here a self-contained outline.
    
   The main idea is to introduce new edge variables ($\xi$ and $\zeta$) that capture the trigonometric terms of~\eqref{eq:pf_eqns_flow} and the asymmetry induced by the losses. 
   These new terms yield an additional set of equations to encode their interdependence, coming from trigonometry. 
   By design, \eqref{eq:pf_eqns_flow} is linear in these new variables, which allows to isolate $\xi$ in the reactive power equations, and $\zeta$ in the active power. 
   One can then substitute $\xi$ and $\zeta$ in the system of trigonometric equalities. 
   These substitutions yield one equation per edge, that features only the voltage magnitudes as unknowns: this is our equivalent system \eqref{eq:final-form eqn}. 
\end{proof_outline}

\begin{remark}\label{rmk:equivalence_of_systems}
    Formally, two systems of equations are called equivalent if they share the exact same solution set. 
    In the scope of this article, we use the following relaxation.
    Consider two systems of equations $\mathcal{T}_1$ and $\mathcal{T}_2$ with solution sets $S_1$ and $S_2$ respectively. 
    Whenever we say that $\mathcal{T}_1$ is \emph{equivalent} to $\mathcal{T}_2$, it means that there exists a bijection $\Phi:S_1\to S_2$ that can be determined from the structure of $\mathcal{T}_1$ and $\mathcal{T}_2$ without any prior knowledge about the solutions. 
    In particular, we mean that there exists a function $\Phi_{p,q,B,G}$ such that for any $\v$ that satisfies \eqref{eq:final-form eqn}, then $\Phi_{{p},{q},B,G}(\v)=(\bm{\theta},\bm{v})$ is a solution for \eqref{eq:pf_eqns}.
\end{remark}

\begin{theorem}[Quadratic form]\label{thm:quadratic}
    Let us denote
    \begin{align}
     \s &\coloneqq\begin{pmatrix}
      \bm{p}\\
      \bm{q}
    \end{pmatrix} 
    &&\text{and} & \v &\coloneqq\begin{pmatrix}
     v_1^2\\
     \vdots\\
     v_n^2
    \end{pmatrix}\, .
    \end{align}
    Then for each edge $e$ of our network, there exists a network-dependent symmetric matrix ${\mathcal{M}^{(e)}\in \mathbb{R}^{3n\times 3n}}$ and the associated quadratic form
    \begin{equation}\label{eq:quadratic_form}
     {\cal Q}^{(e)}(\s, \v):=\begin{pmatrix}
        \s^\top  & \v^\top 
    \end{pmatrix}\mathcal{M}^{(e)}\begin{pmatrix}
        \s \\ \v
    \end{pmatrix}\, ,
    \end{equation} 
    such that finding their roots is equivalent to solving the power flow equations (\ref{eq:pf_eqns}):
\begin{align*}
    \text{\eqref{eq:pf_eqns_flow} is satisfied for every } i\in\mathcal{N} &&\Longleftrightarrow && {\cal Q}^{(e)}(\s, \v)=0\, , \quad \forall e\in\mathcal{E}.
\end{align*}
\end{theorem}

\begin{proof_outline}
Details of the proof can be found in Appendix \ref{app:quadratic_proof}. We provide here a self-contained outline.

An analysis of the coefficients $L^{(e)}_0$ and $L^{(e)}_1$ shows $L_0=\s^\top M^{(e)}_0\s$ and $L_1=\s^\top M^{(e)}_1$ where $M^{(e)}_0$, $M^{(e)}_1$ are network invariant. 
A slight adjustment to $L^{(e)}_2$ for incorporating the left-hand side of \eqref{eq:final-form eqn} gives $M^{(e)}_2$. 
Assembling these matrices as blocks in a symmetric way
\begin{equation}\label{eq:big_M_def}
    \mathcal{M}^{(e)}
    = \begin{pmatrix}
        M^{(e)}_0 & M^{(e)}_1 \\
        {M^{(e)}_1}^\top & M^{(e)}_2
    \end{pmatrix}\, ,
\end{equation}
concludes the proof.
\end{proof_outline}

\begin{remark}\label{rmk:slack_matrix}
The quadratic formulation \eqref{eq:quadratic_form} is valid for any edge $e$ that is not incident to slack, since the term $-4\v_u\v_t$ can be added as the $tu$- and $ut$-th entries of $M^{(e)}_2$. 
However, since $M^{(e)}_2$ is not fit for the slack bus, if $e=\{0,t\}$ then the quadratic form expression has to be more subtle.
At edge $e=\{0,t\}$, 
\begin{equation}\label{eq:quadr_w_slack}
    0 = \begin{pmatrix}
        \s^\top  & \v^\top  & 1
    \end{pmatrix}
    \begin{pmatrix}
        M^{(e)}_0 & M^{(e)}_1 & \bm{0} \\
        {M^{(e)}_1}^\top & M^{(e)}_2 & -2\cdot\hat{e}_t \\
        \bm{0} & -2\cdot\hat{e}_t^\top & 0
    \end{pmatrix}
    \begin{pmatrix}
        \s \\ \v \\ 1
    \end{pmatrix}\, .
\end{equation}
\end{remark}

For an explicit construction of the matrices $M^{(e)}_0$, $M^{(e)}_1$, and $M^{(e)}_2$, the reader is referred to Appendix \ref{app:explicit_M}. 
We also provide Julia implementation for the construction of the quadratic forms $\mathcal{M}^{(e)}$, together with the conversion of $\v$ into the actual value $(v_i, \theta_i)$ of the voltage at each node $i$~\cite{github-repo}.

\section{A novel linearization of the power flow}\label{sec:linear}
As a first and fast approximation, the power flow equations are typically linearized around a known solution. 
Electrical grids are (almost) always operated far from critical points of the state space and the linearization usually provides an accurate approximation of the real, nonlinear solution. 
We show here that the linearization of \eqref{eq:quadratic_form} yields a solution that is indistinguishable from the one of DistFlow, but is valid on a much broader domain of the state space, i.e., further away from the linearization point. 

\subsection{Definition}
Let $(\s_o, \v_o)$ be an equilibrium point of \eqref{eq:quadratic_form}. Given a perturbation of the load profile $\s:=\s_o+\bm{\delta_s}$, one can approximate the corresponding $\bm{\delta_v}$ via a Jacobian linearization of \eqref{eq:quadratic_form} about $(\s_o, \v_o)$:
\begin{equation}\label{eq:linearization}
    \tilde{\bm{\delta_v}}=\Lambda\bm{\delta_s}\, .
\end{equation}
Hence, $\v:=\v_o+\tilde{\bm{\delta_v}}$ is a first-order approximation of the exact solution to \eqref{eq:quadratic_form}. 
Detailed derivation of this matrix $\Lambda$ can be found in Appendix \ref{app:linearization}.

Our linearization method is then compared to other standard approximation of the power flow equations.

\subsection{Methods}
Several synthetic networks are generated with different load profiles $(\bm{p}, \bm{q})$ using the synthetic power grid generator of~\cite{github-repo}. 
For each of them, we first compute a critical scaling factor $\gamma^*$, which is the smallest coefficient $\gamma>0$ such that the load profile $(\gamma\bm{p}, \gamma\bm{q})$ makes \eqref{eq:pf_eqns} unsolvable. 

Then for each synthetic network and several values of $0<\gamma<\gamma^*$, we solve different versions of the power flow equations. 
Namely, we compare the accuracy of our method to a standard Taylor expansion of \eqref{eq:pf_eqns} and to the linearized DistFlow model (LinDistFlow)~\cite[sect. 5.5]{low2026power} (details of the methods in Appendix~\ref{app:linear_methods}). 
We also compare our method to the piecewise linearization of LPAC~\cite{coffrin2014linear}, but the latter performs poorly in our setting. 

Each method then yields an approximate $\tilde \v$ of the voltage $\v$. 
By inserting the corresponding complex voltage $(\tilde v,\tilde \theta)$ in the right-hand side of \eqref{eq:pf_eqns}, one obtains a power vector $\tilde \s=(\tilde p,\tilde q)$.
The (in)accuracy of every approximate $\tilde\v$ is evaluated by computing the relative $\ell_2$-error 
\begin{align}\label{eq:accuracy_of_linear_method}
    {\rm err}_p(\tilde \nu) &\coloneqq \frac{\lVert \tilde{\bm{p}}-\bm{p}\rVert_2}{\lVert\bm{p}\rVert_2}\, , & {\rm err}_q(\tilde \nu) &\coloneqq \frac{\lVert \tilde{\bm{q}}-\bm{q}\rVert_2}{{\lVert\bm{q}\rVert_2}}\, ,
\end{align}
between the output load profile $\tilde\s$ and the exact value $\s$.

\subsection{Results}
\begin{figure}
    \centering
    \includegraphics[width=\textwidth]{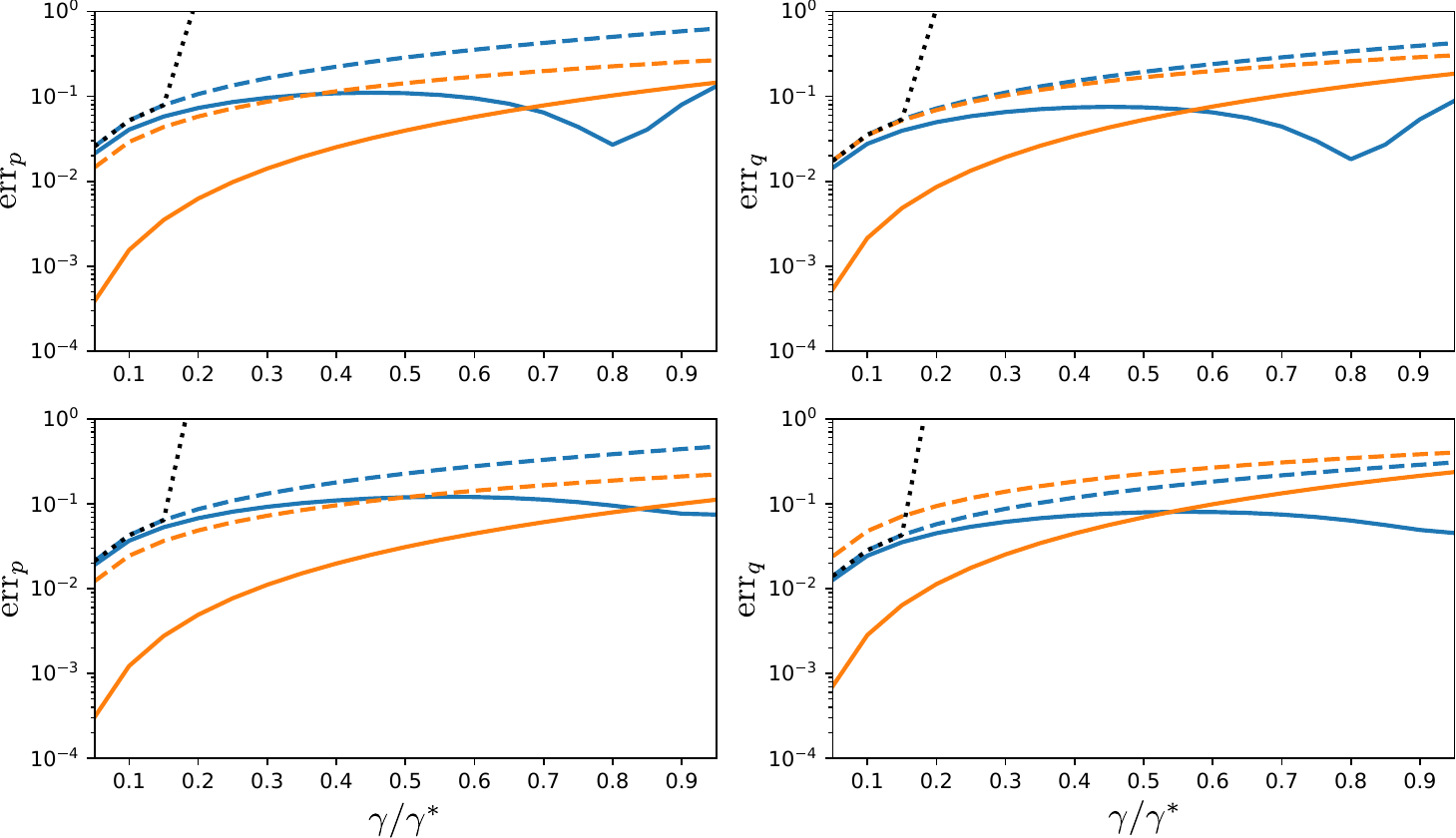}
    \caption{Average inaccuracy of five approximation methods of the power flow equations as a function of the loading rate of the lines. 
    When this rate is zero, it means that no power circulates in the network, and when the rate reaches one, then at least one line of the system is overloaded and the power flows cannot be solved. 
    The left panels show the inaccuracy in $p$ and the right panels show the inaccuracy in $q$.
    The top panels were obtained on case28da from matpower \cite{das1994novel} and the bottom panels where obtained on a synthetic 64-bus network. 
    The blue lines show the inaccuracy of our approximation method, the orange lines correspond to standard Taylor approximation of the original power flow equations, and the black dotted line corresponds to LinDistFlow.
    The dashed and plain lines correspond to first and second order approximations respectively.
    Averages were taken over 30 different load dispatches. }
    \label{fig:stress_to_crash}
\end{figure}

In Figure \ref{fig:stress_to_crash}, we observe a tendency of the linear solvers to lose accuracy as the system approaches its maximal capacity, except for the second-order linearization around \eqref{eq:quadratic_form}. Note however that high stress scenarios (loading rate $\gamma>0.5$) correspond to extreme voltage values such as $\nu < 0.8$ per unit.

It is also worth noting that in most cases, standard methods capture the active power behavior better, whereas linearizing \eqref{eq:quadratic_form} favors accuracy of reactive power flows. 

\section{Higher-order expansion}\label{sec:higher}
The power flow equations \eqref{eq:pf_eqns} express the power consumed or generated at each node as a function of the voltage profile on the network. 
The goal of section \ref{sec:linear} of this work is the inverse process: approximate the impact of a change in load distribution $\ds$ on the voltage profile $\dv$. 
Equation \eqref{eq:linearization} describes the linear component of this approximation, which thanks to Taylor series theory yields a decent precision already.
Indeed, the linearization of a function around an equilibrium point is a widely used process in numerical analysis, and not specific to the framework developed in this paper. 
However, the correspondence \eqref{eq:quadratic_form} between the power flows and a set of quadratic forms allows for an exact formal inversion of the power flow around an equilibrium point.

\subsection{A recursive expression for $\delta_v$}\label{sec:recursive_delta_v}
As in section \ref{sec:linear}, consider an equilibrium point $(\s_o, \v_o)$ for \eqref{eq:quadratic_form}, and another load profile $\s$. 
We look for an expression of the voltage $\v$ so that $\mathcal{Q}^{(e)}(\s, \v)=0$ for every edge $e$. 
By writing $\v=\v_o+\dv$, $\s=\s_o+\ds$ and developing $\mathcal{Q}^{(e)}(\s,\v)=0$ (see section \ref{app:linearization}) one obtains
\begin{equation}\label{eq:delta_v_isolated}
    \dv = T^{-1}\left(\Sigma\ds + (\ds\odot \bm{M_0})\ds + 2(\ds\odot \bm{M_1})\dv + (\dv\odot \bm{M_2})\dv\right)\, ,
\end{equation}
where boldface capital letters denote the ordered collection of all matrices $M_i^{(e)}$ for $e\in\{1,\hdots,n\}$, $\bm{M_i}=[M_i^{(1)},\hdots, M_i^{(n)}]$ and, for convenience, we define a custom left-multiplication $\odot$ as
\begin{equation}
    \bm{w}\odot\bm{M_i} = [\bm{w}\cdot M_i^{(1)},\hdots, \bm{w}\cdot M_i^{(n)}]\in\mathbb{R}^{n\times n}\, .
\end{equation}

\begin{prop}
    The voltage deviation $\dv$ can be written locally as an analytic function of the power deviation $\ds$, provided ${\cal Q}^{(e)}$ is non-singular at $(\s_o,\v_o)$ for all $e$.
\end{prop}

\begin{proof}
    By the Implicit Function Theorem, $\dv$ can be written as a function of $\ds$ in an open neighborhood of $(\s_o,\v_o)$. 
    This function $\dv(\ds)$ satisfies \eqref{eq:delta_v_isolated} by definition, which is polynomial and it is therefore an algebraic function. 
    Finally, any algebraic function is analytic, which concludes the proof.
\end{proof}

\begin{theorem}
    Let $(\s_o,\v_o)$ be such that $\mathcal{Q}^{(e)}=0$ for every edge $e$ and $\s=\s_o+\ds$. 
    Then, the function $\dv(\ds)$ can be formally written in a power series as 
    \begin{align}\label{eq:power-series}
    \sum_{i=1}^{\infty}\bm{z}_i(\ds)\, ,
    \end{align}
    where $\bm{z}_i$ is composed of the $i$-th powers of $\ds$, 
    \begin{align}\label{eq:z_12_defn}
        \bm{z}_1 &= \Lambda\ds\, , &
        \bm{z}_2 &= T^{-1}\left((\ds\odot\bm{M_0})\ds + 2(\ds\odot\bm{M_1})\bm{z}_1 + (\bm{z}_1\odot\bm{M_2})\bm{z}_1\right)\, ,
    \end{align}
     and for $i>2$, 
     \begin{align}\label{eq:z_i_defn}
        \bm{z}_i &= 2T^{-1}(\ds\odot\bm{M_1})\bm{z}_{i-1} + T^{-1}\sum_{j=1}^{i-1}(\bm{z}_j\odot\bm{M_2})\bm{z}_{i-j}\, .
    \end{align}

    In the domain of convergence of (\ref{eq:power-series}), there is equality
    \begin{align}
        \dv(\ds) &= \sum_{i=1}^{\infty}\bm{z}_i(\ds)\, .
    \end{align}
\end{theorem}

\begin{proof}
Assume we can write $\dv(\ds)$ as a power series $\sum_i\bm{z}_i$, where $\bm{z}_i$ contains the $i$-th order terms of the series. 
Then replacing $\dv$ in \eqref{eq:delta_v_isolated} with the series yields
\begin{align}
    \dv &= \bm{z}_1+\bm{z}_2+\hdots\\
    &=T^{-1}\left(\Sigma\ds + (\ds\odot\bm{M_0})\ds + 2(\ds\odot\bm{M_1})(\bm{z}_1+\bm{z}_2+\hdots)\right. \\
    &+ \left.\left((\bm{z}_1+\bm{z}_2+\hdots)\odot\bm{M_2}\right)(\bm{z}_1+\bm{z}_2+\hdots)\right).
\end{align}
Since $(\ds\odot\bm{M_1}) \bm{z}_i$ will contribute to $\bm{z}_{i+1}$ and $(\bm{z}_i\odot\bm{M_2}) \bm{z}_j$ to $\bm{z}_{i+j}$, the expression for $\bm{z}_m$ is obtained by distributivity.

Finally, as $\dv(\ds)$ is analytic, it equals its power series in the domain of convergence.
\end{proof}

As a consequence, the $m$-th order approximate of $\v$ is very easy to compute, whereas the computational burden of the $m$-th order Taylor series of \eqref{eq:pf_eqns} is exponential in $m$.

\subsection{Domain of convergence of the power series}
\begin{figure}
    \centering
    \includegraphics[width=\textwidth]{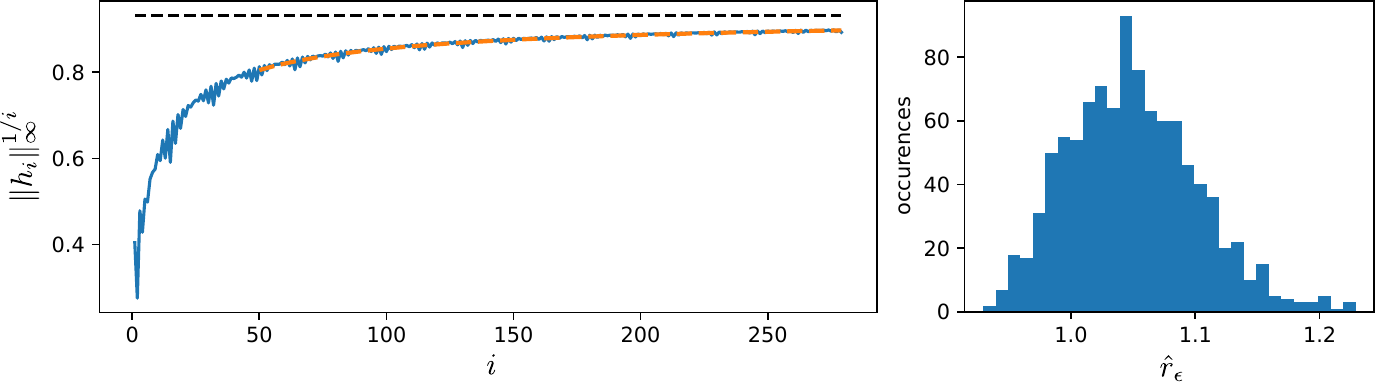}
    \caption{Estimation of the convergence radius $r_\epsilon$ in $\ell_\infty$-norm around the equilibrium point $(\s_o, \v_o)=(\bm{0}, \bm{1})$ of matpower case28da.m \cite{das1994novel}. 
    We took $1000$ random directions $\bm{\epsilon}_s$ and computed the root test $\|\bm{h}_i\|_\infty^{1/i}$ for $i\in\{1,...,279\}$. 
    The plot of $\|\bm{h}_i\|_\infty^{1/i}$ for one direction $\bm{\epsilon}_s$ is shown the left panel (blue line). 
    All the $1000$ directions display a qualitatively similar behavior. 
    We then fitted the function $f(i)$ in (\ref{eq:f-fit}) to the data points for $i\in\{50,...,279\}$.
    The resulting curve is the dashed orange line. 
    According to (\ref{eq:r-hat}), the fit allowed us to estimate the convergence radius $\hat{r}_\epsilon$ associated to direction $\bm{\epsilon}_s$ (black dashed line). 
    The right panel shows the histogram of estimated radii of convergence for $1000$ random directions. 
    }
    \label{fig:root-test}
\end{figure}

Section \ref{sec:recursive_delta_v} gives an exact inversion of the power flow equations by expressing $\v$ as a closed-form function of the power $\s$, given a fixed network. However, this inversion is only valid in its domain of convergence, which by design is in the neighborhood of a valid operating point $(\s_o, \v_o).$ Due to the high complexity and dimension of the solution space, an exact description of this neighborhood is beyond the scope of this paper. However, some convergence estimates can most often be computed numerically.

\begin{defn}
    Let $(\s_o, \v_o)$ be a solution of \eqref{eq:quadratic_form} and $\ds$ be a perturbation of $\s_o$. For a given norm (typically $\ell_2$ or $\ell_\infty$), we write $\gamma:=\lVert\ds\rVert$ and $\bm{\epsilon}_s\coloneqq\frac{1}{\gamma}\ds.$ 
    Let also the sequence of vectors $(\bm{h}_i)_{i\geq 1}$ be defined by
    \begin{equation}
       \bm{h}_i= \frac{1}{\gamma^i}\bm{z}_i\text{ for any $i$}
    \end{equation}
    or recursively by
        \begin{align}\label{eq:h_12_defn}
        \bm{h}_1 &= \Lambda\bm{\epsilon}_s\, , &
        \bm{h}_2 &= T^{-1}\left((\bm{\epsilon}_s\odot\bm{M_0})\bm{\epsilon}_s + 2(\bm{\epsilon}_s\odot\bm{M_1})\bm{h}_1 + (\bm{h}_1\odot\bm{M_2})\bm{h}_1\right)\, ,
    \end{align}
    and for $i>2$,
     \begin{align}\label{eq:z_i_defn}
        \bm{h}_i &= 2T^{-1}(\bm{\epsilon}_s\odot\bm{M_1})\bm{h}_{i-1} + T^{-1}\sum_{j=1}^{i-1}(\bm{h}_j\odot\bm{M_2})\bm{h}_{i-j}\, .
    \end{align}
\end{defn}

Focusing on a single direction $\bm{\epsilon}_s$ allows us to write $\ds$ as a power series of a single variable $\gamma$, 
\begin{align}
    \ds(\gamma) &= \sum_{i=1}^{\infty}\bm{h}_i\gamma^i\, .
\end{align}
Now the Cauchy-Hadamard theorem~\cite[sect.~2.9.2]{pathak2019complex} tells us that the convergence radius of this series $r_\epsilon$ is obtained as
\begin{align}\label{eq:radius}
    \frac{1}{r_\epsilon} &\coloneqq \limsup_{i\to\infty}\left\|\bm{h}_i\right\|_\infty^{1/i}\, .
\end{align}
While rigorously computing the limit in \eqref{eq:radius} is beyond the scope of this manuscript, the root test value $\|\bm{h}_i\|^{1/i}$ appear to converge (see the blue line in the left panel of Figure~\ref{fig:root-test}). 

Furthermore, as exposed in \cite[chap.~VI]{flajolet2009analytic}, near a singularity, the $i$th coefficient of the series expansion of $\dv$ is well approximated as
\begin{align}
    \left\|\bm{h}_i\right\| &\approx C i^{\alpha-1}r_\epsilon^{-i}\, , 
\end{align}
for some constants $\alpha$ and $C$. 
Therefore, one can write
\begin{align}
    \left\|\bm{h}_i\right\|^{1/i} &= \frac{1}{r_\epsilon}\exp\left((\alpha-1)\frac{\log i}{i} + \frac{\log C}{i}\right) \approx \frac{1}{r_\epsilon}\left(1 + (\alpha-1)\frac{\log i}{i} + \frac{\log C}{i}\right)\, ,
\end{align}
where the last approximation is valid in the large-$i$ limit.
By fitting a function 
\begin{align}\label{eq:f-fit}
    f(i) &= a + b\frac{\log i}{i} + c\frac{1}{i}\, ,
\end{align}
to the data points in the left panel of Figure~\ref{fig:root-test} we obtain an estimate of the convergence radius 
\begin{align}\label{eq:r-hat}
    \hat{r}_\epsilon &= \frac{1}{a}\, , 
\end{align}
for each direction $\bm{\epsilon}_s$. 
We show the empirical distribution of $\hat{r}_\epsilon$ for 1000 randomly chosen directions in the right panel of Figure~\ref{fig:root-test}.
Based on this rough study, the radius of convergence appears to be quite homogeneous throughout directions and reasonably large.

\section{Conclusions} \label{sec:conclusions}
We have shown that the power flow equations on radial networks can be reformulated as a quadratic form in powers $\bm{s}$ and (squared) voltage amplitude $\v$. 
While the sequence of substitutions underlying our reformulation are not new individually, to the best of our knowledge, the combination that leads to our quadratic form is new. 
The main strength of our quadratic formulation is that it is exact and only relies on the assumption that the grid is radial, which is true most of the time at the distribution level. 

As a first application of this reformulation of the power flow equations, we wrote the solutions thereof as a series expansion. 
The strength of this series expansion is its recursive form, relying on a few precomputed matrices only. 
The only caveat to the series expansion of the solution is that it is valid only in its convergence domain. 
We have seen numerically that the convergence domain is  rather homogeneous with respect to directions in the $\s$-space.  
A more thorough analysis of the domain of convergence is beyond the scope of this manuscript and will be pursued in future work. 

We notice that the very possibility of talking about convergence domain for the series expansion heavily relies on the analyticity of the solution $\dv$, written as a function of powers $\ds$. 
Analyticity of the solution comes for its algebraicity, meaning that it solves a polynomial equation. 
But the equation is polynomial precisely thank to our reformulation as a collection of quadratic forms.

Further applications of our formulation will be the purpose of future work. 
In particular, this formulation will allow for the application of a whole corpus of tools in the domain of \emph{probabilistic load flows}. 
Again, these investigation will be the purpose of future work.

\appendix
\section{Observations on the incidence matrix}
For the sake of clarity, we will assume in these appendices that nodes in the radial networks considered are labeled following a depth-first algorithm.
Each edge is oriented towards the leaves of the tree.
Of course, all our results are independent of node labeling. 
Recall that with such a labeling, the incidence matrix $E$ is upper triangular. 
For instance, the incidence matrix of the graph in Figure~\ref{fig:varrho_e} is 
\begin{align}\label{eq:E-ex}
    E = \begin{pmatrix}
        -1 & 1 & 0 & 0 & 1 & 0 & 0 & 0 & 0 \\
           &\cellcolor{gray!20}-1 &\cellcolor{gray!20} 1 &\cellcolor{gray!20} 0 & 0 & 0 & 0 & 0 & 0 \\
           &\cellcolor{gray!20}   &\cellcolor{gray!20}-1 &\cellcolor{gray!20} 1 & 0 & 0 & 0 & 0 & 0 \\
           &\cellcolor{gray!20}   &\cellcolor{gray!20}   &\cellcolor{gray!20}-1 & 0 & 0 & 0 & 0 & 0 \\
           &   &   &   &-1 & 1 & 0 & 0 & 1 \\
           &   &   &   &   &-1 & 1 & 1 & 0 \\
           &   &   &   &   &   &-1 & 0 & 0 \\
           &   &   &   &   &   &   &-1 & 0 \\
           &   &   &   &   &   &   &   &-1
    \end{pmatrix}\, .
\end{align}

\subsection{Inverse of a triangular matrix}\label{sec:tri-inverse}
Let $T$ be an upper triangular matrix with nonzero entries on the diagonal. 
Let us decompose $T = \Delta + U$, where $\Delta$ is a diagonal matrix and $U$ is a strictly upper triangular matrix. 
Notice that if these matrices are of size $n\times n$, then $U^n=0$.

The matrix $T$ is invertible and its inverse can be computed as
\begin{align}\label{eq:T-inv}
    T^{-1} &= \Delta^{-1} - \Delta^{-1}U\Delta^{-1} + \Delta^{-1}U\Delta^{-1}U\Delta^{-1} \mp \cdots + (-1)^{n-1}(\Delta^{-1}U)^{n-1}\Delta^{-1}\, .
\end{align}

\subsection{Isolated blocks}\label{sec:isolated}
Let $M$ be a square matrix and $I=\{i_1,i_2,...,i_m\}$ a set of indices. 
Let $M_I$ denote the diagonal block of $M$ formed by indices of $I$. 
We say that $M_I$ is an \emph{isolated block} if $M_{ij}=0$ for all $i\in I$ and $j\notin I$. 

One can verify that, in the incidence matrix of a radial network following our labeling convention, the diagonal block formed by the indices of $\varrho_e$ is an isolated block for any edge $e$. 
For instance, the diagonal block formed by the indices $I=\{2,3,4\}$ in the incidence matrix in \eqref{eq:E-ex} is isolated. 

\begin{prop}\label{prop:isolated}
    Let $M$ and $N$ be two square matrices of the same size and $I$ a set of indices. 
    If the blocks $M_I$ and $N_I$ are both isolated, then the blocks $(M\pm N)_I$ and $(M\cdot N)_I$ is also isolated. 
\end{prop}

\begin{proof}
    Direct application of the definition shows that $(M\pm N)_I$ is isolated. 
    
    By assumption, $M_{ij}=N_{ij}=0$ for any $i\in I$ and $j\notin I$. 
    Let us fix $i\in I$ and $j\notin I$, then 
    \begin{align}
        (M\cdot N)_{ij} &= \sum_{k}M_{ik}N_{kj} = \sum_{k\in I}M_{ik}\underbrace{N_{kj}}_{=0} + \sum_{k\notin I}\underbrace{M_{ik}}_{=0}N_{kj} = 0\, .
    \end{align}
    Therefore, $(M\cdot N)_I$ is isolated.
\end{proof}

\begin{remark}
    In a block-diagonal matrix, any diagonal block is isolated.
\end{remark}

\begin{cor}\label{cor:inv-isolated}
    Let $T$ be an upper triangular matrix with nonzero diagonal elements, let $I$ be a set of indices, and let $T_I$ be an isolated block. 
    Then $(T^{-1})_I$ is an isolated block.
\end{cor}

\begin{proof}
    Let us decompose $T=\Delta + U$ with $\Delta$ diagonal and $U$ strictly upper triangular. 
    In particular, $\Delta_I$, $(\Delta^{-1})_I$ and $U_I$ are all isolated. 
    We conclude by noticing that in \eqref{eq:T-inv}, the matrix $T^{-1}$ is constructed by products and sums of $\Delta^{-1}$ and $U$. 
    Then Proposition~\ref{prop:isolated} concludes the proof. 
\end{proof}

\section{Proof of Theorem \ref{thm:equivalence}}
\label{sec:proof1}
The proof of Theorem~\ref{thm:equivalence} mostly relies on a sequence of substitutions. 
In this section we first introduce some necessary notations and then proceed with the substitutions. 
We conclude with a comment on the system of equations' structure. 

\subsection{Lossy flows and matricial formulation}
We start by introducing some notations.
\begin{defn}
Define the voltage product matrix $W$ and the losses diagonal matrix as, for every edge $e=(i,j)$,
\begin{align}
    W&:=\text{diag}(w_{e})\\
    K&:=\text{diag}(k_{e})=\text{diag}(G_{ij}/B_{ij}).
\end{align}
According to Remark \ref{rmk:orientation}, the sink of the edge corresponding to the $e$-th entry of these diagonal matrices is also labeled $e$.
Define also the diagonal matrices $\mathcal{B},\,\mathcal{G}\in\mathbb{R}^{n\times n}$ as
\begin{align}
    \mathcal{B}_{ii} &\coloneqq \sum_{j\sim i}B_{ij}\, , &
    \mathcal{G}_{ii} &\coloneqq \sum_{j\sim i}G_{ij}.
\end{align}
Finally, the \emph{edge lossy flows} $\bm{\xi}$ and $\bm{\zeta}$ are defined for every edge $e=(i,j)$, 
\begin{align}
    \xi_{e} &\coloneqq x_{ij} - k_{ij}\sqrt{1-x_{ij}^2}\, , & \zeta_{e} &\coloneqq x_{ij} + k_{ij}\sqrt{1-x_{ij}^2}\, .
\end{align}
\end{defn}

By definition, these new variables obey the following constraint for each edge $e=(i,j)$, 
\begin{align}\label{eq:constraint}
    x_{ij}^2 &= \left(\frac{\xi_{e}+\zeta_{e}}{2}\right)^2 = 1 - \left(\frac{\zeta_{e}-\xi_{e}}{2k_{e}}\right)^2\, .
\end{align}
Note that this equality comes from the correspondence between $\sin(\theta_i-\theta_j)$ and $x_{ij}$, together with the $\sin^2(\alpha) = 1-\cos^2(\alpha)$ equality.

The point is to translate \eqref{eq:pf_eqns_flow} in terms of these new variables. 
We start with the active power flow.
For each $i\in\{1,...,n\}$, 
\begin{align}
    p_i &= \sum_{j\sim i}B_{ij}w_{ij}\left(x_{ij}-k_{ij}\sqrt{1-x_{ij}^2}\right)+B_{ij}k_{ij}v_i^2 \notag \\
    &= \sum_{e=(i,j)}B_{ij}w_{ij}\xi_e - \sum_{e=(j,i)}B_{ij}w_{ij}\zeta_e + \sum_{j\sim i}B_{ij}k_{ij}v_i^2\, . \label{eq:pf_subs}
\end{align}
Where we used that, since edges are oriented, if $e=(i,j)$ then $x_{ij} - k_{ij}\sqrt{1-x_{ij}^2}=\xi_e$ and $x_{ji} - k_{ji}\sqrt{1-x_{ji}^2}=-\zeta_e$.
Equation~\eqref{eq:pf_subs} directly translates in matricial form, using the decomposition of the incidence matrix, 
\begin{equation}\label{eq:matricial_ac}
\bm{p} = E_+W\bm{\xi} - E_-W\bm{\zeta}+\mathcal{G}\v
\end{equation}
hence
\begin{equation}\label{eq:zeta}
    \bm{\zeta}=W^{-1}E_-^{-1}\left(E_+W\bm{\xi}-\bm{p}+\mathcal{G}\v\right)
\end{equation}
The key requirement here is for the matrix $E_-$ to be invertible, which comes from the choice of orientation as discussed in Remark \ref{rmk:orientation}.

We follow with reactive power equation
\begin{align*}
    q_i &= \sum_{j\sim i}B_{ij}w_{ij}\left(-k_{ij}x_{ij}-\sqrt{1-x_{ij}^2}\,\right)+B_{ij}v_i^2\\
    &= \mathcal{B}_{ii}v_i^2 +\sum_{e=(i,j)}B_{ij}w_{ij}\left(-k_{ij}\frac{\xi_{e}+\zeta_{e}}{2}-\frac{\zeta_{e}-\xi_{e}}{2k_{ij}}\right)\\
    & +\sum_{e=(j,i)}B_{ij}w_{ij}\left(k_{ij}\frac{\xi_{e}+\zeta_{e}}{2}-\frac{\zeta_{e}-\xi_{e}}{2k_{ij}}\right)\\
    &= \mathcal{B}_{ii}v_i^2 + \sum_{e=(i,j)}\frac{B_{ij}w_{ij}}{2k_{ij}}\left((1-k_{ij}^2)\xi_{e}-(1+k_{ij}^2)\zeta_{e}\right)\\
    &+\sum_{e=(j,i)}\frac{B_{ij}w_{ij}}{2k_{ij}}\left((1+k_{ij}^2)\xi_{e}-(1-k_{ij}^2)\zeta_{e}\right).
\end{align*}
For more compact writing, let us denote $K_\pm\coloneqq K^{-1}\pm K=K^{-1}(I_n\pm K^2)$. 
The $n$ equations for reactive power can be combined in the following matricial equation
\begin{align}\label{eq:matricial_reac}
\begin{split}
    \bm{q} &=\mathcal{B}\v + \frac{1}{2}\Big(E_+K^{-1}((I-K^2)W\bm{\xi}-(I+K^2)W\bm{\zeta}) \\
    & + E_-K^{-1}((I+K^2)W\bm{\xi}-(I-K^2)W\bm{\zeta})\Big).
\end{split}
\end{align}
Using \eqref{eq:zeta} to substitute $\bm{\zeta}$ into \eqref{eq:matricial_reac} leads to
\begin{align}
\begin{split}
    \bm{q} &= \frac{1}{2}\left(E_+K_-W+E_-K_+W-E_+K_+E_-^{-1}E_+W-E_-K_-E_-^{-1}E_+W \right)\bm{\xi}\\
    &+ \frac{1}{2}\left(E_+K_++E_-K_-\right)E_-^{-1}(\bm{p}-\mathcal{G}\v)+\mathcal{B}\v\, .
\end{split}
\end{align}
The matrices $W$ and $K_\pm$ commute since they are diagonal. Hence, one can write
\begin{equation}\label{eq:xi}
    \bm{\xi}=W^{-1}A^{-1}\left(\bm{q}-C\bm{p}- D\v\right)
\end{equation}
where
\begin{align}
A &= \frac{1}{2}\left(E_+K_-+E_-K_+-E_+K_+E_-^{-1}E_+{-}E_-K_-E_-^{-1}E_+ \right)\label{def:A}\\ 
C &=\frac{1}{2}(E_+K_++E_-K_-)E_-^{-1} \label{def:C}\\
D &=\left(\mathcal{B}-C\mathcal{G}\right)\label{def:D}
\end{align} are network invariant matrices.

\subsection{Substitute $\xi$ and $\zeta$ in the Pythagorean constraint \eqref{eq:constraint}}
Finally, one can use \eqref{eq:zeta} and \eqref{eq:xi} to write \eqref{eq:constraint} as a $n$-dimensional system of equations depending solely on $W$ and $\v=v^2$. For a given edge $e$, \eqref{eq:constraint} yields
{\footnotesize
\begin{align}
    1 &= \left(\frac{\xi_e+\zeta_e}{2}\right)^2 + \left(\frac{\xi_e-\zeta_e}{2k_e}\right)^2\notag\\
    &= \left(\frac{\xi_e+(W^{-1}E_-^{-1}\left(E_+W\bm{\xi}-\bm{p}+\mathcal{G}\v\right))_e}{2}\right)^2 
    + \left(\frac{\xi_e-(W^{-1}E_-^{-1}\left(E_+W\bm{\xi}-\bm{p}+\mathcal{G}\v\right))_e}{2k_e}\right)^2\notag\\
    &= \left(\frac{((AW)^{-1}\left(\bm{q}-C\bm{p}-D\v\right))_e+(W^{-1}E_-^{-1}\left(E_+W((AW)^{-1}\left(\bm{q}-C\bm{p}-D\v\right))-\bm{p}+\mathcal{G}\v\right))_e}{2}\right)^2\notag\\
    &+ \left(\frac{((AW)^{-1}\left(\bm{q}-C\bm{p}-D\v\right))_e-(W^{-1}E_-^{-1}\left(E_+W((AW)^{-1}\left(\bm{q}-C\bm{p}-D\v\right))-\bm{p}+\mathcal{G}\v\right))_e}{2k_e}\right)^2\notag\\
    \begin{split}\label{eq:pythagoras_expanded}&= \left(\frac{(W^{-1}A^{-1}\left(\bm{q}-C\bm{p}-D\v\right))_e+(W^{-1}E_-^{-1}\left(E_+A^{-1}\left(\bm{q}-C\bm{p}-D\v\right)-\bm{p}+\mathcal{G}\v\right))_e}{2}\right)^2\\
    &+ \left(\frac{(W^{-1}A^{-1}\left(\bm{q}-C\bm{p}-D\v\right))_e-(W^{-1}E_-^{-1}\left(E_+A^{-1}\left(\bm{q}-C\bm{p}-D\v\right)-\bm{p}+\mathcal{G}\v\right))_e}{2k_e}\right)^2 \end{split}
\end{align}
}

\begin{prop}\label{rmk:A_is_invertible}
    The matrix $$A=\frac{1}{2}\big(E_+K_-+E_-K_+-E_+K_+E_-^{-1}E_+{-}E_-K_-E_-^{-1}E_+ \big)$$ is invertible. 
\end{prop}
\begin{proof}
    By the labeling convention illustrated in \eqref{eq:E-ex}, the incidence matrix $E$ is triangular superior. 
    Moreover, $E_-$ is diagonal (dia), as well as $E_-^{-1}$, and $E_+$ is strictly triangular superior (sts). 
    Recall also that the matrices $K_+$ and $K_-$ are diagonal. 
    Therefore, the matrix
    \begin{equation}\label{eq:A_is_invertible}
        A=\frac{1}{2}\big(\overbrace{E_+K_-}^{\textbf{sts}} + \overbrace{E_-K_+}^{\textbf{dia}} - \overbrace{E_+K_+E_-^{-1}E_+}^{\textbf{sts}} - \overbrace{E_-K_-E_-^{-1}E_+}^{\textbf{sts}} \big)
    \end{equation}
    is triangular superior as well. 
    Since the diagonal entries are (the half of) those of $E_-K_+$, we compute
    \begin{equation}
        \left(E_-K_+\right)_{ee}=B_e\cdot \left(\frac{B_e}{G_e}+\frac{G_e}{B_e}\right)=G_e+\frac{B_e^2}{G_e}\neq 0
    \end{equation}
    and conclude that $A$ has nonzero diagonal elements. 
    Following the discussion in section~\ref{sec:tri-inverse}, the matrix $A$ is invertible. 
\end{proof}

This system is free of any dependency in the phase angles, but the voltage magnitudes appear both in $W$ and $\v$. To address this, we switch back to a system with only nodal unknowns by translating $W_{ee}^2=(v_iv_j)^2=\nu_i\nu_j$ for $e=(i,j).$

\subsection{Build one equation per edge}

By multiplying both sides of \eqref{eq:pythagoras_expanded} with $4w_e^2$, one obtains
\begin{align}\label{eq:per_edge}
\begin{split}
    4w_e^{2} &= \left((A^{-1}\left(\bm{q}-C\bm{p}-D\v\right))_e\right.\\
    &+\left.(E_-^{-1}\left(E_+A^{-1}\left(\bm{q}-C\bm{p}-D\v\right)-\bm{p}+\mathcal{G}\v\right))_e\right)^2\\
    &+ \frac{1}{k_e^2}\left((A^{-1}\left(\bm{q}-C\bm{p}-D\v\right))_e
    \right.\\
    &-\left.(E_-^{-1}\left(E_+A^{-1}\left(\bm{q}-C\bm{p}-D\v\right)-\bm{p}+\mathcal{G}\v\right))_e\right)^2.
    \end{split}
\end{align}

Developing the squares in \eqref{eq:per_edge} immediately yields the second degree expression 
\begin{equation}\label{eq:L_eqn_all_summands}
    \scalebox{1}{$\displaystyle 4\nu_t\nu_u = L_{0}^{(e)} + \sum_{i=1}^nL_{1,i}^{(e)}\nu_i+\sum_{i,j=1}^nL_{2,ij}^{(e)}\nu_i\nu_j$}.
\end{equation}
The last section of this proof leverages the tree structure of the network to filter out the zero summands in equation \eqref{eq:L_eqn_all_summands}.

\subsection{Only the entries of $\varrho_e$ need to be summed}
This section highlights the sparsity pattern of the system. 
Namely, we show that only the voltage of the nodes of $\varrho_e$ appears in the right-hand side of \eqref{eq:L_eqn_all_summands}. 
Recall that $\varrho_e$ is the set of all nodes downstream of edge $e$ in the rooted tree~\eqref{eq:rho_e}. 
Let us introduce the following edge-valued vectors of $\mathbb{R}^n$:
\begin{align}\label{eq:abcd}
\begin{split}
    \bm{\alpha} &= A^{-1}(\bm{q}-C\bm{p})\, , \\
    \bm{\beta} &= E_-^{-1}(E_+A^{-1}(\bm{q}-C\bm{p})-\bm{p})\, , \\
    \bm{\gamma} &= -A^{-1}D\v\, , \\
    \bm{\delta} &= E_-^{-1}(\mathcal{G}-E_+A^{-1}D)\v\, .
\end{split}
\end{align}
Then \eqref{eq:per_edge} can be summarized as 
\begin{equation}\label{eq:greek_letters}
    4w_e^{2} = \left(\alpha_e + \gamma_e + \beta_e + \delta_e \right)^2+\frac{1}{k_e^2}\left(\alpha_e + \gamma_e - \beta_e - \delta_e\right)^2,
\end{equation}
so that the only dependencies in $\v$ are introduced linearly by $\bm{\gamma}$ and $\bm{\delta}.$

\begin{prop}\label{gamma-delta dependency}
    Let $e$ be a fixed edge. Then 
    \begin{align}
        {\gamma_e}\pm{\delta_e} &= \sum_{i\in\varrho_e}y_i\nu_i\, ,
    \end{align}
    where $y_i$ are network-dependent coefficients, so that the right-hand side of the equation depends only on the voltages of the nodes of $\varrho_e.$ Note that if $e=(t,u)$, then $t\notin\varrho_e, u\in\varrho_e$.
\end{prop}

\begin{proof}
    We consider a (directed) edge $e=(t,u)$, and compute $(\bm{\gamma}\pm\bm{\delta})_e$: 
    \begin{align}\label{eq:to-be-isolated}
        \gamma_e\pm\delta_e &= \big( \underbrace{(-A^{-1}D \pm E_-^{-1}\mathcal{G} \mp E_-^{-1}E_+A^{-1}D)}_Z\v\big)_e\, .
    \end{align}
    We will show that in each matrix involved in $Z$, the block formed by $\varrho_e$ is isolated.

    As discussed in section~\ref{sec:isolated}, in matrices $E_{\pm}$, $K_{\pm}$, ${\cal B}$, and ${\cal G}$, the blocks formed by $\varrho_e$ are isolated for any edge $e$. 
    As detailed in \eqref{def:A}, \eqref{def:C}, and \eqref{def:D}, matrices $A$ and $D$ are constructed as products and sums of the above matrices. 
    Therefore, $A_{\varrho_e}$ and $D_{\varrho_e}$ are isolated. 
    Finally, because $A$ is upper triangular, by Corollary~\ref{cor:inv-isolated}, the block $(A^{-1})_{\varrho_e}$ is isolated. 

    We conclude that for the whole matrix $Z$, the block formed by $\varrho_e$ is isolated. 
    Then computing $(Z\nu)_e$ and using the definition of an isolated block, 
    \begin{align}
        (Z\nu)_e &= \sum_k Z_{ek}\nu_k = \sum_{k\in\varrho_e} Z_{ek}\nu_k\, ,
    \end{align}
    which concludes the proof.
\end{proof}

As a consequence, the excedentary summands of \eqref{eq:L_eqn_all_summands} can be removed.

\section{Proof of Theorem \ref{thm:quadratic}}\label{app:quadratic_proof}

Equation \eqref{eq:greek_letters} highlights the dependency in $\v$, $\bm{p}$, and $\bm{q}$. 
In particular, each one appears exclusively with degree two. 
It is then a simple matter of regrouping the terms to build three network-invariant matrices $ M_0^{(e)}$,  $M_1^{(e)}$, $\tilde M_2^{(e)}$ that yield the following equality:

\begin{equation}\label{eq:tilde_M}
    4\nu_t\nu_u =\s^\top M_{0}^{(e)}\s + \s^\top M_{1}^{(e)}\v+\v^\top \tilde M_{2}^{(e)}\v,
\end{equation}
where the power terms are grouped in the vector $\s = (\bm{p}^\top, \bm{q}^\top)^\top$.

For convenience, in this section, we omit the superscript with edge label in the network matrices $M_0$, $M_1$, and $M_2$.

\subsection{Explicit construction of matrices $M$}\label{app:explicit_M}
To build the matrices of \eqref{eq:tilde_M}, let us introduce the network matrices $H_\alpha$, $H_\beta$, $H_\gamma$, and $H_\delta$ to highlight the linear dependencies of $\bm{\alpha}$, $\bm{\beta}$, $\bm{\gamma}$, and $\bm{\delta}$ from \eqref{eq:abcd} in either power or voltage, 

\begin{align}
\begin{split}
    \bm{\alpha} &=: H_\alpha\s\, ,\\
    \bm{\beta} &=: H_\beta\s\, ,\\
    \bm{\gamma} &=: H_\gamma\v\, ,\\
    \bm{\delta} &=: H_\delta\v\, .
\end{split}
\end{align}

Therefore, \eqref{eq:greek_letters} can be developed as follows:
\begin{align*}
    4w_e^{2} &= \left(\alpha_e + \gamma_e + \beta_e + \delta_e \right)^2+\frac{1}{k_e^2}\left(\alpha_e + \gamma_e - \beta_e - \delta_e\right)^2\\
    &= (\alpha_e + \beta_e)^2 + \frac{1}{k_e^2}(\alpha_e-\beta_e)^2\\
    &+ 2(\alpha_e+\beta_e)(\gamma_e+\delta_e)+\frac{2}{k_e^2}(\alpha_e-\beta_e)(\gamma_e-\delta_e)\\
    &+(\gamma_e+\delta_e)^2+\frac{1}{k_e^2}(\gamma_e-\delta_e)^2\\
    &=\left(\left(H_\alpha+H_\beta+\frac{1}{k_e^2}(H_\alpha-H_\beta) \right)_e\s\right)^2\\
    &+2\left(H_\alpha+H_\beta\right)_e\s\left(H_\gamma+H_\delta\right)_e\v+\frac{2}{k_e^2}\left(H_\alpha-H_\beta\right)_e\s\left(H_\gamma-H_\delta\right)_e\v\\
    &+\left(\left(H_\gamma+H_\delta+\frac{1}{k_e^2}(H_\gamma-H_\delta) \right)_e\v\right)^2\\
    &=\s^\top M_0\s + \s^\top M_1\v + \v^\top \tilde{M}_2\v.
\end{align*}

This equality relies on the following definitions: 
\begin{align}
    M_0&=\left(H_\alpha+H_\beta\right)_e\cdot\left(H_\alpha+H_\beta\right)_e^\top +\frac{1}{k_e^2}\left(H_\alpha-H_\beta \right)_{e}\cdot\left(H_\alpha-H_\beta \right)_{e} ^\top , \\
    M_1&=2\left(H_\alpha+H_\beta\right)_{e} \cdot\left(H_\gamma+H_\delta\right)_{e}^\top +\frac{2}{k_e^2}\left(H_\alpha-H_\beta\right)_{e}\cdot\left(H_\gamma-H_\delta\right)_{e}^\top ,\\
    \tilde{M}_2&=\left(H_\gamma+H_\delta\right)_e\cdot\left(H_\gamma+H_\delta\right)_e^\top +\frac{1}{k_e^2}\left(H_\gamma-H_\delta \right)_{e}\cdot\left(H_\gamma-H_\delta \right)_{e} ^\top .
\end{align}

Finally, for equalizing the left-hand side to zero, define $M_2$ for every edge $e=(t,u)$ as $M_{2,ij}=\tilde{M}_{2,ij}$ for any pair $\{i,j\}\neq\{t,u\}$ and $M_{2,tu}=M_{2,ut}=-2$. 
If edge $e$ is incident to the slack bus ($t=0$), refer to Remark \ref{rmk:slack_matrix} for dealing with the $\nu_u$-linear term in the left-hand side.

\section{Details about linearization}
\subsection{Construction of the linearization matrix $\Lambda$} \label{app:linearization}

 Consider an equilibrium point $(\s_o, \v_o)$  that satisfies
 \begin{equation}
     {\cal Q}^{(e)}(\s_o, \v_o)=\begin{pmatrix}
        \s_o^\top  & \v_o^\top 
    \end{pmatrix}\mathcal{M}^{(e)}\begin{pmatrix}
        \s_o \\ \v_o
    \end{pmatrix}=0\, ,
 \end{equation} 
for every edge $e$.
Then, let 
\begin{align}
    \begin{pmatrix}
        \bm{p}\\
        \bm{q}
    \end{pmatrix} = \s = \s_o + \bm{\delta_s}\, ,
\end{align}
be a different operating point. 
Provided that the system is still feasible, then there exists $\v$ that satisfies \eqref{eq:quadratic_form} at operating point $\s$. 
We denote $\bm{\delta_v}$ the induced voltage perturbation $\bm{\delta_v}:=\v-\v_o$. 
For every edge $e$ (assume for simplicity of notation that $0\notin e$, the case where $e$ connects the slack is treated in remark \ref{rmk:slack_linearization}), the following equality holds,
\begin{align*}
    0 &= \begin{pmatrix}
        (\s_o+\bm{\delta_s})^\top  & (\v_o+\bm{\delta_v})^\top 
    \end{pmatrix}\mathcal{M}\begin{pmatrix}
        \s_o+\bm{\delta_s} \\ \v_o+\bm{\delta_v}
    \end{pmatrix}\\
    &=\begin{pmatrix}
        \bm{\delta_s}^\top  & \bm{\delta_v}^\top 
    \end{pmatrix}\mathcal{M}\begin{pmatrix}
        \s_o\\ \v_o
    \end{pmatrix} + \begin{pmatrix}
        \s_o^\top  & \v_o^\top 
    \end{pmatrix}\mathcal{M}\begin{pmatrix}
        \bm{\delta_s} \\ \bm{\delta_v}
    \end{pmatrix} + \begin{pmatrix}
        \bm{\delta_s}^\top  & \bm{\delta_v}^\top 
    \end{pmatrix}\mathcal{M}\begin{pmatrix}
        \bm{\delta_s} \\ \bm{\delta_v}
    \end{pmatrix}\\
    &=2\begin{pmatrix}
        \s_o^\top  & \v_o^\top 
    \end{pmatrix}\mathcal{M}\begin{pmatrix}
        \bm{\delta_s} \\ \bm{\delta_v}
    \end{pmatrix} + \mathcal{O}(\delta^2)\\
    &= 2\s_o^\top M_0\bm{\delta_s} + \v_o^\top M_1^\top \bm{\delta_s}+\s_o^\top M_1\bm{\delta_v}+2\v_o^\top M_2\bm{\delta_v}\, . 
\end{align*}
Defining
\begin{align} 
    \bm{\tau}(e) &\coloneqq \s_o^\top M_1+2\v_o^\top M_2\, , \\
    \bm{\sigma}(e) &\coloneqq -\left(2\s_o^\top M_0+\v_o^\top M_1\right)\, ,
\end{align}
we obtain the following equality for each edge $e$
\begin{align} 
    \bm{\tau
    }(e)\bm{\delta_v} = \bm{\sigma}(e)\bm{\delta_s}\, .
\end{align}

\begin{remark}\label{rmk:slack_linearization}
    All the same development can be done on the basis of \eqref{eq:quadr_w_slack} to account for the slack term $-4\cdot1\cdot\v_t$ in the equation corresponding to the edge $e=(0,t)$, and it yields $\bm{\tau}(e)=\s_o^\top M_1+2\v_o^\top M_2-4\hat{e}_t$.
\end{remark}

We organize the vectors $\bm{\tau}$ and $\bm{\sigma}$ in matrices:
\begin{align}\label{eq:tau_sigma_defn}
    T &= \begin{pmatrix}
    \tau(1)\\
    \tau(2)\\
    \vdots\\
    \tau(n)
\end{pmatrix}\, ,
& \Sigma &= \begin{pmatrix}
    \sigma(1)\\
    \sigma(2)\\
    \vdots\\
    \sigma(n)
\end{pmatrix}
\end{align}
and define 
\begin{align}
    \Lambda &\coloneqq T^{-1}\Sigma\, .
\end{align}
The resulting linearization reads 
\begin{equation}
    \v\approx\v_o+\tilde{\bm{\delta_v}}=\v_o+\Lambda(\s-\s_o).
\end{equation}

\subsection{Other linear methods}\label{app:linear_methods}

The first-order approximation of the quadratic form \eqref{eq:quadratic_form} presented in section \ref{sec:linear} was compared with two standard linear methods for radial power flow: LinDistFlow \cite{baran1989optimal} and a Jacobian linearization around the standard power flow equations \eqref{eq:pf_eqns}. 
LinDistFlow was computed using the Julia implementation in \cite{github-ldf}. 
The approximate voltage $(\tilde v,\tilde\theta)$ by the Jacobian is obtained by 
\begin{equation}
    J^{-1}\begin{pmatrix}  \bm{p}-\bm{p}_o\\
 \bm{q}-\bm{q}_o
\end{pmatrix}+\begin{pmatrix}
    \bm{\theta}_o\\
    \bm{v}_o
\end{pmatrix}
=\begin{pmatrix}
    \tilde{\bm{\theta}}\\
    \tilde{\bm{v}}
\end{pmatrix}
\end{equation}
where $J=\begin{pmatrix}
    J_{p\theta} & J_{pv}\\
    J_{q\theta} & J_{qv}
\end{pmatrix}$ is evaluated at voltage $(\bm{\theta}_o,\bm{v}_o).$ Explicitly,
\begin{equation}
    J_{ij}=\begin{cases}
         {\displaystyle\frac{\partial s_i}{\partial \theta_j}}(\bm{\theta}_o,\bm{v}_o)&\text{if $j\leq n$}\vspace{1.5mm}\\
          \displaystyle\frac{\partial s_i}{\partial \v_{k}}(\bm{\theta}_o,\bm{v}_o)&\text{if $j> n$, with $k=j-n.$}\\
    \end{cases}
\end{equation}

\section*{Acknowledgments}
We are grateful to Marc Gillioz for many involved and enlightening discussions. 
We thank Florian D\"orfler for his trust and guidance throughout this project.

\end{document}